\documentclass[11pt,a4paper]{article}
\usepackage[margin=26mm]{geometry}
\usepackage{amsmath,amssymb,amsthm,mathtools}
\usepackage[T1]{fontenc}
\usepackage{lmodern}
\usepackage{microtype}
\usepackage[colorlinks=true,linkcolor=blue,citecolor=blue,urlcolor=blue]{hyperref}
\usepackage{enumitem}
\allowdisplaybreaks[2]
\newtheorem{theorem}{Theorem}[section]
\newtheorem{lemma}[theorem]{Lemma}
\newtheorem{proposition}[theorem]{Proposition}
\theoremstyle{remark}
\newtheorem{remark}[theorem]{Remark}
\newcommand{\R}{\mathbb R}
\newcommand{\one}{\mathbf 1}
\newcommand{\Om}{\Omega}

\newcommand{\Ls}{\mathcal L_s}

\numberwithin{equation}{section}
\newcommand{\step}[1]{\par\medskip\noindent\textbf{#1.}\enspace}
\newcommand{\HH}{\mathcal H_s}
\newcommand{\BB}{\mathbb B_s}
\newcommand{\doilink}[1]{\href{https://doi.org/#1}{\textsc{doi}}}
\title{Small-time global null-controllability of slightly superlinear heat~equations beyond the $3/2$~barrier}
\author{K\'evin Le Balc'h\thanks{Inria, team CAGE, and Laboratoire Jacques-Louis Lions, Sorbonne Universit\'e, Paris, France. \texttt{kevin.le-balc-h@inria.fr}.}}
\date{}
\begin{document}
\maketitle
\begin{abstract}
In this article, we consider the semilinear heat equation
$\partial_t y-\Delta y+Ky\log^p(2+|y|)= h \one_\omega$
on a smooth bounded domain $\Om\subset\R^n$, with homogeneous
Dirichlet boundary conditions and a control acting in an arbitrary
nonempty open subset $\omega$ of $\Om$.
For every $K\in\R$ and $1<p<2$, we prove that the equation is small-time globally null-controllable, i.e., for every time $T>0$ and every initial
datum $y_0 \in L^{\infty}(\Omega)$, there exists $h \in L^{\infty}((0,T)\times\omega)$ such that the associated solution $y$ vanishes at time $T$, that is $y(T)=0$ in $\Omega$. In the range $p \in [3/2,2)$, our result answers the question raised by Fern\'andez-Cara and Zuazua in 2000 for this class of nonlinearities.
The main idea is to use the Carleman weight to split the nonlinearity
into a linear term with a Lipschitz potential and a remainder.
We apply a Carleman estimate of Zhu and Zhuge to the resulting linear
operator and treat the remainder by the source term method of Ervedoza,
Lemoine and M\"unch.
\end{abstract}

{\small\tableofcontents\par}
\section{Introduction}
\subsection{Presentation of the problem and main result}
Let $n\ge1$, let $\Om$ be a bounded connected open subset of $\R^n$
with smooth boundary and let $\omega$ be a nonempty open subset of $\Om$.
For $T>0$, we set
\[
 Q=(0,T)\times\Om,\qquad Q_\omega=(0,T)\times\omega,\qquad
 \Sigma=(0,T)\times\partial\Om.
\]
We consider the control system
\begin{equation}\label{eq:main}
\begin{cases}
y_t-\Delta y+f(y)= h \one_\omega &\text{in }Q,\\
y=0 &\text{on }\Sigma,\\
y(0)=y_0.
\end{cases}
\end{equation}

Here $y$ is the state, $h$ is the control and $y_0$ is the initial datum.
We consider the family of nonlinearities
\begin{equation}\label{model}
 f(r)=Kr\log^p(2+|r|),\qquad r\in\R,
\end{equation}
where $K\in\R$ and $p>1$. Our main result is the following.

\begin{theorem}\label{thm:main}
Let $1<p<2$ and $K\in\R$. Then \eqref{eq:main} with $f$ given by
\eqref{model} is small-time globally null-controllable. More precisely,
for every $T>0$ and every $y_0\in L^\infty(\Om)$, there exists a control
$h\in L^\infty(Q_\omega)$ such that the corresponding solution
$y\in C([0,T];L^2(\Om))\cap L^\infty(Q)$ exists on $[0,T]$ and satisfies
\begin{equation}\label{target}
 y(T,\cdot)=0\quad\text{in }\Om.
\end{equation}
\end{theorem}

For the family of nonlinearities \eqref{model}, Theorem~\ref{thm:main}
answers a question raised by Fern\'andez-Cara and Zuazua in \cite{FCZ00}.
As recalled in Section~\ref{sec:state} below, the new range is $3/2\le p<2$.
We discuss other nonlinearities in Section~\ref{sec:other}.

\subsection{State of the art}\label{sec:state}
When $f=0$, small-time global null-controllability of the heat equation
follows from the works of Lebeau and Robbiano \cite{LR95} and Fursikov
and Imanuvilov \cite{FI96}.

A classical approach to the semilinear problem is to write $f(y)=a(y)y$, to solve the linear control
problem with potential $a(v)$ for a given function $v$, and then to
look for a fixed point $y=v$. We refer to the pioneering work of
Zuazua \cite{Z93} on the semilinear wave equation
for an early use of this approach. See also the book by Coron
\cite[Chapter~4, Remark~4.25]{C07} for applications to the semilinear heat equation.

For the heat equation, this argument yields local null-controllability
in any positive time under suitable regularity assumptions on $f$ near
the origin, provided that $f(0)=0$ (see, for instance,
\cite[Theorem 1.3]{LB20}). To obtain a global result, one has to
control the size of the trajectory as the size of $v$ increases.
When $f$ is globally Lipschitz and $f(0)=0$, the potentials $a(v)$
are uniformly bounded. The difficulty arises when $f$ grows faster
than linearly at infinity. We refer to Fabre, Puel and Zuazua
\cite{FPZ95} for approximate controllability and to
\cite{FC97,B00,FCZ00} for null-controllability in the superlinear case.
See also \cite{DFCGZ02} for nonlinearities depending on the gradient.

More precisely, in 2000, Fern\'andez-Cara and Zuazua \cite{FCZ00} proved, under their
local regularity assumptions on $f$, small-time global
null-controllability whenever
\begin{equation}\label{growth}
 \lim_{|r|\to\infty}\frac{|f(r)|}{|r|\log^{3/2}(2+|r|)}=0.
\end{equation}
One striking feature of this result is that it applies to equations for
which the free solution may blow up. In the same work, assuming that
$\Om\setminus\overline\omega$ contains a ball, they proved that for
\[
 f(r)=\int_0^{|r|}\log^p(1+\sigma)\,d\sigma,\qquad p>2,
\]
and every $T>0$, there exist initial data for which no bounded control
can prevent blow-up before time $T$.

In the dissipative case $K>0$ in \eqref{model},
the maximum principle guarantees global existence of the uncontrolled
solution. One might therefore expect dissipation to help steer the
solution to zero. However, dissipation also limits the influence of
the control away from $\omega$. Indeed, assuming again that
$\Om\setminus\overline\omega$ contains a ball, Ani\c{t}a and Tataru
\cite[Theorem 3]{AT02} showed that small-time global
null-controllability fails for $f(r)=r\log^p(1+|r|)$ when $p>2$.

In contrast, global null-controllability holds in sufficiently large
time for this dissipative nonlinearity. The proof consists in letting the system
evolve freely until the solution is sufficiently small and then applying
a local null-controllability result. The key point is that the waiting time
can be chosen independently of the initial datum.

For $K>0$, the same small-time obstruction applies to \eqref{model}
when $p>2$. In view of Theorem~\ref{thm:main}, this leaves open the
limiting case $p=2$. For the more general question of growth conditions
on $f$, we refer to \cite{FCZ00,C07b,Z07}.

Let us recall how the large-time argument can be adapted when the
nonlinearity is dissipative on only one half-line. In
\cite[Theorems 2.2 and 2.5]{LB20}, we considered, in particular,
$f(r)=\pm|r|\log^p(2+|r|)$, $1<p<2$. The first step consists in steering the solution
to a state of prescribed sign in arbitrarily small time. For instance,
for the plus sign, one steers the solution to a nonnegative state.
One can then let the equation evolve freely. By comparison with the
corresponding ordinary differential equation, the solution becomes
small after a time independent of the size of the state reached in the
first step. Local null-controllability concludes the argument.
To the best of my knowledge, \cite{LB20} was the first global
null-controllability result for nonlinearities allowing blow-up in
the range $3/2\le p<2$. At the endpoint $p=2$, the growth assumption
in \cite{LB20} is $f(r)=o(|r|\log^2(2+|r|))$ as $|r|\to\infty$,
which excludes the exact power $|r|\log^2(2+|r|)$.

There are two difficulties in applying this strategy to our problem.
First, the waiting time prevents us from prescribing an arbitrarily
small final time. Second, for $K<0$ in \eqref{model}, neither half-line
is dissipative. This second difficulty was already pointed out in
\cite[Remark 2.7]{LB20} for $f(r)=-r\log^p(1+|r|)$.

Another approach is to treat the nonlinearity as a source term.
We refer to Liu, Takahashi and Tucsnak \cite{LTT13} for the introduction
of the source term method in the context of local controllability of
parabolic equations, to \cite{LMM21,ELM23} for constructive approaches
to the semilinear heat equation and to \cite{HLP23} for stochastic
parabolic equations. A feature of \cite{ELM23,HLP23} that will be
particularly useful here is the explicit dependence of the estimates
for the controlled trajectory on the Carleman parameter.

The range $1<p<2$ also arises naturally in the study of blow-up.
For the uncontrolled equation with $K<0$ in \eqref{model}, the
integral $\int_1^\infty dr/(r\log^p(2+r))$ is finite precisely when
$p>1$. This is the threshold for finite-time blow-up of the associated
ordinary differential equation. The exponent $2$, in turn, concerns
the spatial extent of blow-up. For nonnegative initial data, if
blow-up occurs in finite time, it occurs throughout $\Om$ when
$1<p<2$, whereas for $p=2$ the blow-up set contains a nonempty open
subset of $\Om$. This distinction goes back to Lacey \cite{L86}.
Galaktionov and V\'azquez \cite{GV93} studied regional blow-up
at $p=2$ in one space dimension. In recent work with Philippe Souplet \cite{LS}, we obtained
precise blow-up estimates even when the nonlinear source acts only
in part of the domain.

\subsection{Strategy of the proof}\label{sec:fixedpoint_intro}
Let us explain the three ingredients of the proof.

\step{First ingredient. The cost of the linear control}
Given a tentative trajectory $v$ bounded by $R$, the potential in the
argument of \cite{FCZ00} is $a(v)=K\log^p(2+|v|)$. The estimate for the
cost of the control of the linear equation with potential $a$ involves
the factor
\[
 \exp\big(C(1+T^{-1}+T\|a\|_\infty+\|a\|_\infty^{2/3})\big).
\]
By choosing a control time of order $\min(T,(1+\|a\|_\infty)^{-1/2})$,
one can bound the contribution of the first three terms in the
exponent by $C(1+T^{-1}+\|a\|_\infty^{1/2})$. The last term remains.
Since $\|a(v)\|_\infty\le |K|\log^p(2+R)$, one is led to compare
$\exp(C(\log R)^{2p/3})$ with $R$ as $R$ tends to infinity.
This explains the exponent $3/2$ in \eqref{growth}.

The optimality of the exponent $2/3$ in the linear estimate is linked to the observability constant of the adjoint equation. This latter one is closely
related to the Landis conjecture on the decay
at infinity of solutions to Schr\"odinger equations in $\R^n$.
Duyckaerts, Zhang and Zuazua \cite{DZZ08} used Meshkov's complex-valued
counterexample to establish the optimality of the exponent $2/3$ for
parabolic systems. In dimensions $n\ge3$, the recent counterexample
of Frank and Ivanisvili \cite[Theorem 1]{FI26} allows one to apply the
same argument to a single equation with a real-valued potential.
Thus, when $\Om\setminus\overline\omega$ contains a ball, the exponent
$2/3$ is also optimal in this setting for the above estimate uniform in $T$.

For the nonnegative-controllability problem in \cite{LB20}, it suffices
by duality to consider nonnegative solutions of the adjoint equation.
This sign condition allowed us to prove an $L^1$ Carleman estimate
and thereby reduce the exponent $2/3$ to $1/2$ for bounded potentials.

The recent work of Zhu and Zhuge \cite{ZZ25} shows that one can
nevertheless replace $2/3$ by $1/2$ for Lipschitz potentials, at the
expense of additional terms involving their space and time derivatives.
The difficulty in applying their result directly to $a(v)$ lies in
estimating its derivatives. Indeed, even for a smooth function $v$,
we only have, almost everywhere,
\[
 |\nabla a(v)|\le C\log^{p-1}(2+|v|)\frac{|\nabla v|}{2+|v|}.
\]
Near a zero of $v$, the denominator provides little control over the
gradient. For instance, if $K\ne0$ and $v(x)=Rx_1$ on the unit ball,
then $\|\nabla a(v)\|_\infty$ is of order $R$. With such a bound, the
gradient term in the estimate of \cite{ZZ25} grows faster than $\log R$
in the exponent, so one cannot close the fixed point argument by
applying that estimate directly to $a(v)$. We shall instead apply
\cite{ZZ25} to a potential chosen \emph{before} the fixed point argument.

\step{Second ingredient. A gain of one logarithm}
The starting point is the following elementary estimate. For $R\ge2$
and $|r|\le R$, we have
\begin{equation}\label{simple}
 |f(r)-K(\log R)^p r|\le CR(\log R)^{p-1}.
\end{equation}
One might be tempted to linearize the remainder in \eqref{simple}.
However, letting $r$ tend to zero gives
\[
 \sup_{0<|r|\le R}\frac{|f(r)-K(\log R)^p r|}{|r|}
 \ge |K|\big((\log R)^p-(\log 2)^p\big).
\]
Dividing by $|r|$ thus loses the gain of one logarithm in \eqref{simple}.
We shall therefore follow the source term method
of Ervedoza, Lemoine and M\"unch \cite{ELM23}. More precisely, given
a tentative trajectory $v$, we keep the potential on the left-hand
side and treat the whole remainder as a prescribed source. Formally,
for a constant $R$, this amounts to solving
\[
 \partial_t y-\Delta y+K(\log R)^p y
 =\one_\omega h+\underbrace{K(\log R)^p v-f(v)}_{F_R(v)}.
\]
The quantity to be estimated is now $F_R(v)/R$. By \eqref{simple},
it is of order at most $(\log R)^{p-1}$ whenever $|v|\le R$.
This is precisely the gain of one logarithm that we need.

\step{Third ingredient. The choice of $R$}
There remains a difficulty. An arbitrary bounded source acting up to
time $T$ need not be compatible with the final condition \eqref{target}.
Following \cite{ELM23}, we measure the source and the controlled
trajectory with the same exponential weight. More precisely, once we
have reduced the problem to zero initial data, the Carleman estimate
gives, by duality, a controlled trajectory $w$ satisfying
\[
 \|w/R_s\|_2\le Cs^{-3/2}\|F/R_s\|_2,
\]
where $F$ is the source term and $R_s(t,x)=e^{s(B-\beta(t,x))}$ tends to zero
as $t$ tends to either $0$ or $T$.

The key idea is to replace the constant $R$ in \eqref{simple} by
$R_s=e^{sB}e^{-s\beta}$, which coincides with the Carleman weight up to the factor $e^{sB}$, independent of $t$ and $x$. Since $R_s$ may be smaller than one, we take the
positive part of its logarithm and set
\begin{equation}\label{choice}
 \boxed{\quad R\longleftarrow R_s(t,x),\qquad
 a_s(t,x)=K\big((\log R_s(t,x))_+\big)^p.\quad}
\end{equation}
The potential $a_s$ and its first derivatives are bounded by $Cs^p$.
Thus, to apply the Carleman estimate of \cite{ZZ25}, it suffices to
choose $s$ large compared with $s^{p/2}$.

To use the idea behind \eqref{simple}, we also need a pointwise bound
on $w$. A bootstrap argument allows us to work with the bound
$|w|\le R_s\Lambda_s^m$, where $\Lambda_s(t)=s/(t(T-t))$ and $m$ is a
fixed integer. The extra factor $\Lambda_s^m$ costs only a factor
$\log s$ in the estimate of the normalized source. In view of the
gain of $s^{-3/2}$ in the duality estimate, the two conditions we need
are therefore
\[
 s^{p/2}=o(s),\qquad s^{p-1}\log s=o(s^{3/2}).
\]
The first condition is the more restrictive one and gives $p<2$.

\medskip

In Section~\ref{sec:carleman}, we establish the Carleman estimate for
the potential $a_s$. In Section~\ref{sec:linear}, we construct the
controlled trajectory and derive the pointwise estimate.
Section~\ref{sec:nonlinear} is devoted to the reduction to zero initial
data and the estimate of the nonlinear remainder. We conclude the proof
of Theorem~\ref{thm:main} in Section~\ref{sec:fixedpoint} by applying
Schauder's fixed point theorem. Finally, we discuss possible extensions
and open questions in Section~\ref{extensions}.

\subsection*{On the genesis of the proof and the use of artificial intelligence}

I would like to say a few words about the rather unusual circumstances under which the proof presented in this paper was obtained.

The problem raised by Fern\'andez-Cara and Zuazua has been particularly dear to me for many years. I first thought about it during my PhD, following a suggestion by my advisor Karine Beauchard to exploit improved Carleman estimates for sufficiently regular potentials. I came back to this idea on several occasions, in particular after the recent work of Zhu and Zhuge, but I was never able to close the fixed-point argument. I also spent quite some time thinking about this problem with Sylvain Ervedoza, investigating, among other things, this very same direction.

From April to July 2026, Lucas Genthner and I also explored this
strategy during his master's thesis, without the help of artificial
intelligence. Using the Carleman estimate of Zhu and Zhuge \cite{ZZ25},
we were able to prove the following result. For $3/2\le p<2$, $T>0$,
$K\in\R$ and $\kappa\ge2$, consider
\[
 f_\kappa(r)=Kr\log^p(\kappa+|r|).
\]
Both in the dissipative case $K>0$ and in the non-dissipative case
$K<0$, there exists a radius $R=R(T,\Om,\omega,p,K,\kappa)$
such that, for every $y_0\in L^\infty(\Om)$ with $\|y_0\|_\infty<R$,
one can find $h\in L^\infty(Q_\omega)$ for which the solution of
\eqref{eq:main} with $f=f_\kappa$ belongs to $L^\infty(Q)$ and
satisfies $y(T,\cdot)=0$. The point was that, for fixed $T$, $\Om$,
$\omega$, $p$ and $K$, we could take $R\to+\infty$ as $\kappa\to+\infty$.

Our proof relied on the first ingredient described above. For the
potential $a_\kappa(v)=K\log^p(\kappa+|v|)$ and any space or time
derivative $D$ of first order, we have almost everywhere, for smooth $v$,
\[
 |D(a_\kappa(v))|
 \le p|K|\frac{\log^{p-1}(\kappa+|v|)}{\kappa+|v|}\,|Dv|
 \le C_p|K|\frac{\log^{p-1}\kappa}{\kappa}\,|Dv|.
\]
Thus, even near a zero of $v$, the denominator is at least $\kappa$.
By taking $\kappa$ large, we could make the coefficient of $|Dv|$
arbitrarily small. This still left open the problem of controlling
arbitrarily large initial data for a fixed $\kappa$.

During the summer of 2026, following the disproof of Landis' conjecture for real-valued potentials, I became convinced that one could hardly hope to solve the problem by improving the dependence of the observability constant on the $L^\infty$-norm of a general potential. I started experimenting with ChatGPT, proposing several strategies to attack the problem, including the one based on the Carleman estimate of Zhu and Zhuge \cite{ZZ25}. Although the partial results obtained at that time were far from satisfactory, they reinforced my belief that the relevant threshold should indeed be $p=2$. I then set the problem aside for a few months.

In November, I resumed these experiments with ChatGPT. After exploring several directions, I obtained, with its assistance, the proof presented in this paper. I would like to be very explicit about the respective contributions. The idea of exploiting the regularity of the potential was one that I had been pursuing for years. I have since heard that several other people in the PDE control community had already pursued the same idea. However, the introduction of the space-time dependent weight $R_s$ and the associated decomposition of the nonlinearity, which are the key ingredients of the present proof, came entirely from ChatGPT. I had previously considered somewhat similar decompositions, but it had never occurred to me to introduce a quantity depending on both time and space in this way. I found this idea particularly clever. In hindsight, though, the idea seems quite natural to me in light of three papers. Fern\'andez-Cara and Zuazua \cite{FCZ00} show how the cost of the linear control enters the fixed point argument, Ervedoza, Lemoine and M\"unch \cite{ELM23} use the same weight for the source and the trajectory, and Zhu and Zhuge \cite{ZZ25} show how to take advantage of the regularity of the potential.

My first reaction was to share the argument with Sylvain Ervedoza, both because of the many discussions we had had about this problem over the years and because of his contributions to the development of the source term method, which plays an important role in the proof. We decided to take some time to digest the argument, understand its mechanisms and rewrite it together.

A few days ago, however, following the release of a new generation of large language models, one of the colleagues with whom I had shared the result informed me that she had been able to obtain a solution to the problem simply by submitting its statement to ChatGPT Astra~6.3, without any further mathematical guidance. Moreover, the proof proposed by Astra was essentially the same as the one I had obtained a few weeks earlier with ChatGPT's assistance.

I must confess that this news made me rather sad. I therefore decided, somewhat hastily, to put together the present manuscript, with the assistance of Codex, in order to make a human-readable version of the proof available on arXiv as soon as possible. I am not particularly proud of having felt the need to hurry in this way. But I have loved this problem for many years, and one sometimes does foolish things for love.

The present manuscript is thus a first account of the argument, which I am posting under my sole name. Its purpose is also to provide a mathematical reference on which I can build and refer safely in the coming months. We intend to prepare, together with Sylvain Ervedoza, a more thorough and hopefully more illuminating version of this work for submission to a journal. I also have in mind several related questions that I would have been happy to discuss here, but which, given the present circumstances, I prefer to keep to myself for the time being.

I take full responsibility for the mathematical content of the present manuscript, including any errors that may remain.

\paragraph{Acknowledgments.}
I would like to thank warmly all the colleagues in the PDE control
community with whom I have discussed this problem over the years.
I am particularly grateful to Enrique Fern\'andez-Cara and Enrique
Zuazua for posing a question that has kept me thinking for so long.
I am very grateful to Karine Beauchard and Michel Pierre for our
many discussions about this problem during my PhD.
I would also like to thank Pierre Lissy and, more recently, Ludovick
Gagnon, with whom I explored a different approach, Diego A. Souza and Roman Vanlaere with whom I am looking at this problem from a different point of view, as well as Jean-Michel Coron, Hoai-Minh Nguyen and Philippe
Souplet for our many discussions on blow-up and control.

I owe a special debt of gratitude to Sylvain Ervedoza. Over the years,
we have spent many hours trying to solve this problem together.
It has meant a great deal to me to be able to share this proof with him
and to work through it together.

\paragraph{Notation.}
We reduce $\omega$, if necessary, to a ball compactly contained in
$\Om$. We write $\|\cdot\|_q$ for the $L^q(Q)$ norm unless otherwise
specified. Constants $C$ may change from line to line and depend on
the fixed data, including $T$ and $B$ once chosen, but are independent
of $s$. We set $r_+=\max(r,0)$.

\section{A Carleman estimate with a potential}\label{sec:carleman}
\subsection{The Carleman estimate of Zhu and Zhuge}
We follow \cite[Section 3]{ZZ25}. Let $\Om'\Subset\omega$ be a
nonempty open set. By \cite{FI96} there exists $\xi\in C^2(\overline\Om)$
such that
\[
 \xi>0\ \text{in }\Om,\qquad \xi=0\ \text{on }\partial\Om,\qquad
 |\nabla\xi|>0\ \text{on }\overline\Om\setminus\Om'.
\]
We use the notation of \cite[(3.1)--(3.2)]{ZZ25}, denoting their fixed
constant $s$ by $s_0$ and their large parameter $\tau$ by $s$.
For $s_0>1$ sufficiently large and $\lambda>0$, we set
\begin{align}
 \beta(t,x)&=\frac{e^{2\lambda s_0\|\xi\|_\infty}
 -e^{\lambda(s_0\|\xi\|_\infty+\xi(x))}}{t(T-t)},\label{beta}\\
 \eta(t,x)&=\frac{e^{\lambda(s_0\|\xi\|_\infty+\xi(x))}}{t(T-t)},
 \qquad \rho_s(t,x)=e^{-s\beta(t,x)}.\label{eta}
\end{align}
\begin{lemma}[{\cite[Lemma 3.2]{ZZ25}}]\label{zz}
Fix $\lambda$ sufficiently large. There exists $C>0$ such that for
$V\in W^{1,\infty}(Q;\R)$ and
\begin{equation}\label{threshold}
 s\ge C\left(T+T^2+T^2\left(\|V\|_\infty^{1/2}
 +\|\nabla V\|_\infty^{1/2}+\|\partial_t V\|_\infty^{1/3}\right)\right)
\end{equation}
one has, for every smooth $q$ vanishing on $\Sigma$,
\begin{align*}
 &\iint_Q\rho_s^2\left(\lambda^4(s\eta)^3|q|^2+
 \lambda^2s\eta|\nabla q|^2+\frac{|\Delta q|^2+|\partial_t q|^2}{s\eta}\right)\\
 &\quad\le C\iint_Q\rho_s^2|\partial_t q+\Delta q+Vq|^2
 +C\lambda^4\iint_{Q_\omega}\rho_s^2(s\eta)^3|q|^2 .
\end{align*}
\end{lemma}
From now on, $\lambda$ and $s_0$ are fixed.

\subsection{Absorption of the logarithmic potential}
Let $B>0$ be independent of $s$. For $(t,x)\in Q$, we set
\begin{equation}\label{eq:R}
 \boxed{\quad R_s(t,x)=e^{s(B-\beta(t,x))},\qquad
 \Lambda_s(t)=\frac{s}{t(T-t)}.\quad}
\end{equation}
As announced in \eqref{choice}, we define the potential by
\[
 a_s(t,x)=K\big((\log R_s(t,x))_+\big)^p
 =Ks^p(B-\beta(t,x))_+^p
\]
and set $\Ls=\partial_t-\Delta+a_s$.

The exponential weight $R_s$ determines the size of the controlled
trajectory and of the source term. We shall use the time-dependent
weight $\Lambda_s$ to keep track of the powers of $s$ and of the
singularities at $t=0,T$ in the bootstrap argument.
Indeed, by \eqref{beta}--\eqref{eta}, uniformly in $(t,x)\in Q$,
\[
 s\eta(t,x)\asymp s\beta(t,x)\asymp\Lambda_s(t),
 \qquad \Lambda_s(t)\ge\frac{4s}{T^2},
\]
where the comparison constants are independent of $s$.
\begin{proposition}\label{absorb}
For all $s$ large enough and every smooth $q$ vanishing on $\Sigma$,
\begin{align}\label{eq:carleman}
 &\iint_Q R_s^2\left(\Lambda_s^3|q|^2+\Lambda_s|\nabla q|^2
 +\Lambda_s^{-1}(|q_t|^2+|\Delta q|^2)\right)\\
 &\qquad\le C\left(\iint_Q R_s^2|\Ls^*q|^2
       +\iint_{Q_\omega} R_s^2\Lambda_s^3|q|^2\right).\notag
\end{align}

\end{proposition}
\begin{proof}
Since $\beta(t,x)$ tends to $+\infty$ uniformly in $x$ as $t$ tends
to $0$ or $T$, the set $\{\beta<B\}$ is contained in a strip
$[\delta_B,T-\delta_B]\times\Om$ for some $\delta_B>0$.
In particular, $\nabla\beta$ and $\partial_t\beta$ are bounded on
this set. Since $p>1$, for $D=\partial_t$ or $\partial_{x_i}$,
\[
 Da_s=-Kps^p(B-\beta)_+^{p-1}D\beta \qquad \text{in}\ Q.
\]
Thus
\begin{equation}\label{eq:potential}
 \|a_s\|_\infty+\|\nabla a_s\|_\infty+\|\partial_t a_s\|_\infty
 \le C_B|K|s^p .
\end{equation}
Let us check \eqref{threshold} with $V=-a_s$. In view of
\eqref{eq:potential}, it suffices to have
\[
 s\ge C_{B,T}\left(1+|K|^{1/2}s^{p/2}+|K|^{1/3}s^{p/3}\right).
\]
Since $p<2$, both $p/2$ and $p/3$ are strictly less than one. Hence,
for $s$ large enough,
\[
 C_{B,T}\left(|K|^{1/2}s^{p/2}+|K|^{1/3}s^{p/3}\right)\le \frac{s}{2}.
\]
We can thus absorb these two terms into the left-hand side and it
suffices to take $s\ge 2C_{B,T}$ in addition.
We multiply the estimate of Lemma~\ref{zz} by $e^{2sB}$ and use
$e^{sB}\rho_s=R_s$ and $s\eta\asymp\Lambda_s$ to obtain
\eqref{eq:carleman}.
\end{proof}
\begin{remark}
The usual strategy of Fern\'andez-Cara and Zuazua \cite{FCZ00}
consists in applying the Carleman estimate with $V=0$ and absorbing
the potential term into the left-hand side. In our case, this amounts
to absorbing
\[
 \iint_Q R_s^2 |a_s|^2 |q|^2
 \le C s^{2p}\iint_Q R_s^2 |q|^2
\]
by the term $\iint_Q R_s^2\Lambda_s^3|q|^2$. Since $\Lambda_s\ge 4s/T^2$, this argument requires comparing
$s^{2p}$ with $s^3$ and thus gives the restriction $p<3/2$ for
arbitrary $K$.
\end{remark}

\section{Construction of the controlled trajectory}\label{sec:linear}
\subsection{A duality argument in \texorpdfstring{$L^2$}{L2}}
We first construct a controlled trajectory for a source of the form
$R_sG$. The key point for the fixed point argument is to estimate
$w/R_s$ in terms of $G$, keeping track of the dependence on $s$.

\begin{proposition}\label{prop:linear}
For every $s$ large enough, there exists a bounded linear map
$G\in L^2(Q)\mapsto(w,h)\in L^2(Q)\times L^2(Q_\omega)$ such that
\begin{equation}\label{eq:lin}
 \left\{\begin{aligned}
 &\Ls w=R_sG+\one_\omega h &&\text{in }Q,\\
 &w=0 &&\text{on }\Sigma,\\
 &w(0,\cdot)=w(T,\cdot)=0 &&\text{in }\Om
 \end{aligned}\right.
\end{equation}
and
\begin{equation}\label{eq:energy}
 \left\|\frac{w}{R_s}\right\|_2+
 \left\|\frac{h}{R_s\Lambda_s^{3/2}}\right\|_{L^2(Q_\omega)}
 \le Cs^{-3/2}\|G\|_2 .
\end{equation}
\end{proposition}
\begin{proof}
We use a variational argument as in \cite{ELM23,LT24}, in the spirit
of the Hilbert Uniqueness Method \cite{L88}.

\step{Step 1. Construction of the control and of the trajectory}
Let $\HH$ be the completion of the smooth functions on $\overline Q$
vanishing on $\Sigma$ for the norm
\[
 \|q\|_{\HH}^2=\iint_Q R_s^2|\Ls^*q|^2+
 \iint_{Q_\omega}R_s^2\Lambda_s^3|q|^2 .
\]
By \eqref{eq:carleman} and $\Lambda_s\ge 4s/T^2$,
\begin{equation}\label{dualbound}
 s^{3/2}\|R_sq\|_2\le C\|R_s\Lambda_s^{3/2}q\|_2\le C\|q\|_{\HH}.
\end{equation}
It follows from \eqref{dualbound} that the functional
\[
 J(q)=\frac12\|q\|_{\HH}^2-\iint_Q R_sGq
\]
is continuous, strictly convex and coercive on $\HH$. Its unique
minimizer $P$ is characterized by the Euler--Lagrange equation
\begin{equation}\label{eq:riesz}
 \iint_Q R_s^2\Ls^*P\,\Ls^*q+
 \iint_{Q_\omega}R_s^2\Lambda_s^3Pq=\iint_Q R_sGq
 \qquad(q\in\HH).
\end{equation}
This suggests setting
\begin{equation}\label{eq:wh}
 w=R_s^2\Ls^*P\quad\text{in }Q,\qquad
 h=-R_s^2\Lambda_s^3P\quad\text{in }Q_\omega .
\end{equation}
Indeed, \eqref{eq:riesz} now reads
\[
 \iint_Q w\Ls^*q=\iint_Q(R_sG+\one_\omega h)q .
\]
This is precisely \eqref{eq:lin} by transposition, since the test
functions are arbitrary at both $t=0$ and $t=T$. For fixed $s$ the
source and control belong to $L^2$, so $w$ is also the usual energy
solution. The linearity follows from \eqref{eq:riesz}.

\step{Step 2. Weighted estimates}
Taking $q=P$ in \eqref{eq:riesz} and using \eqref{dualbound} gives
\[
 \|P\|_{\HH}^2=\iint_Q R_sGP
 \le Cs^{-3/2}\|G\|_2\|P\|_{\HH}.
\]
We obtain \eqref{eq:energy} immediately from the identity
\[
 \left\|\frac{w}{R_s}\right\|_2^2+
 \left\|\frac{h}{R_s\Lambda_s^{3/2}}\right\|_{L^2(Q_\omega)}^2
 =\|P\|_{\HH}^2 .
\]
This concludes the proof.
\end{proof}

\subsection{From \texorpdfstring{$L^2$ to $L^\infty$}{L2 to Linfinity}}
Our goal is now to obtain an $L^\infty$ estimate for the controlled
trajectory. Indeed, to estimate the logarithm in $f(w)$, we need a
pointwise bound on $w$. The important point is to keep the exponential
weight $R_s$ of \eqref{eq:energy}. As we shall see in
Section~\ref{sec:nonlinear}, we can afford to lose a power of $\Lambda_s$.

Fix an integer $J>(n+2)/2$ and set $m=3J$.
\begin{proposition}\label{prop:pointwise}
For $s$ sufficiently large, the functions constructed in
Proposition~\ref{prop:linear} satisfy
\begin{equation}\label{supest}
 \left\|\Lambda_s^{-m}\frac{w}{R_s}\right\|_\infty+
 \left\|\Lambda_s^{3/2-m}R_sP\right\|_\infty
 \le Cs^{-3/2}\left(\|G\|_2+\|\Lambda_s^{-m}G\|_\infty\right).
\end{equation}
In particular, $h\in L^\infty(Q_\omega)$ whenever the right-hand side
of \eqref{supest} is finite.
\end{proposition}

We postpone the proof to Appendix~\ref{app:bootstrap}. It relies on
the bootstrap argument of \cite[Section 4.3]{LB19}, inspired by the
work of Coron, Guerrero and Rosier \cite{CGR10} on a system with a
cubic coupling term and going back to Barbu \cite{Barbu02}.
Here, in view of \eqref{eq:wh}, we improve the integrability of the
trajectory and of the adjoint variable simultaneously.

\section{Reduction to zero initial data and estimate of the remainder}\label{sec:nonlinear}
\subsection{Removing the initial datum}
The trajectories constructed in Section~\ref{sec:linear} vanish at
both $t=0$ and $t=T$. To use them for a given $y_0$, we write
$y=\bar y+w$, where $\bar y$ coincides with the uncontrolled solution
for a short time and is then cut off. This removes the initial datum
at the expense of introducing a source term. Indeed, setting
$g=\partial_t\bar y-\Delta\bar y+f(\bar y)$, we see that $w$ must satisfy
\[
 \partial_t w-\Delta w+f(\bar y+w)-f(\bar y)=h\one_\omega-g,
 \qquad w(0,\cdot)=w(T,\cdot)=0.
\]
The source $-g$ only acts while we cut off the uncontrolled solution.
In particular, its support stays away from both time endpoints, so
we can make $g/R_s$ exponentially small by choosing $B$ appropriately.

\begin{proposition}\label{lift}
There exist $0<2\delta<T$, $\bar y\in C([0,T];L^2(\Om))\cap L^\infty(Q)$
and $g\in L^\infty(Q)$ supported in $[\delta,2\delta]\times\overline\Om$
such that
\[
 \left\{\begin{aligned}
 \partial_t\bar y-\Delta\bar y+f(\bar y)&=g &&\text{in }Q,\\
 \bar y&=0 &&\text{on }\Sigma,\\
 \bar y(0,\cdot)&=y_0 &&\text{in }\Om,\\
 \bar y&=0 &&\text{in }[2\delta,T]\times\Om .
 \end{aligned}\right.
\]
One can choose $B$ in \eqref{eq:R} independently of $s$ so that
$\|g/R_s\|_\infty\le Ce^{-s}$.
\end{proposition}
\begin{proof}
Let $M=\|y_0\|_\infty+1$. Truncate $f$ outside $[-M,M]$ by
extending it by constants, and denote the resulting globally Lipschitz
function by $f_M$. Let $Y$ be the solution of \eqref{eq:main} with
$h=0$ and $f$ replaced by $f_M$. By the comparison principle,
\[
 \|Y(t)\|_{L^\infty(\Om)}
 \le \|y_0\|_{L^\infty(\Om)}+t\|f_M\|_{L^\infty(\R)} .
\]
Choose $0<2\delta<T$ so that $2\delta\|f_M\|_{L^\infty(\R)}\le1$.
Then $|Y|\le M$ on $[0,2\delta]\times\Om$, so $f_M(Y)=f(Y)$ there.
Thus $Y$ solves the original uncontrolled equation on $[0,2\delta]$.

Let $\chi\in C^\infty([0,T])$ be equal to one on $[0,\delta]$ and
to zero on $[2\delta,T]$. Setting $\bar y=\chi Y$, we obtain
\begin{equation}\label{eq:g}
 g=\partial_t\bar y-\Delta\bar y+f(\bar y)
 =\chi'Y+f(\chi Y)-\chi f(Y).
\end{equation}
In particular, $g$ is bounded and vanishes outside
$[\delta,2\delta]\times\overline\Om$. We now fix
\[
 B\ge 1+\max_{[\delta,2\delta]\times\overline\Om}\beta .
\]
Then $R_s\ge e^s$ on the support of $g$, whence
\begin{equation}\label{eq:gsmall}
 \|g/R_s\|_\infty\le e^{-s}\|g\|_\infty .
\end{equation}
This concludes the proof.
\end{proof}

\begin{remark}
Another possibility would be to use a weight which is nonsingular at
$t=0$, as in Badra, Ervedoza and Guerrero \cite{BEG} and Ervedoza,
Glass and Guerrero \cite[Section 3.1, Theorem 3.3]{EGG}.
In fact, for the equation $\Ls y=R_sG+\one_\omega h$ with $y(0)=y_0$,
the functional in \eqref{eq:riesz} would contain the additional term
$\int_\Om y_0q(0)$. A Carleman estimate controlling the initial trace
would allow one to keep this term. With our weight, a test function
supported in $[0,\varepsilon]$ with a fixed nonzero initial value can
have arbitrarily small $\HH$ norm as $\varepsilon\to0$, by exponential
decay. Using a one-sided weight would require checking the dependence
on $a_s$ in that estimate and treating the initial trace in the
bootstrap. Proposition~\ref{lift} allows us to use Lemma~\ref{zz} directly.
\end{remark}
\subsection{Estimate of the normalized remainder}
We fix $\bar y,g,B$ as in Proposition~\ref{lift}. Let us return to
the source $F_R(v)$ introduced in Section~\ref{sec:fixedpoint_intro}.
For a given $v$, it measures the error made by replacing $f(v)$ by
$K(\log R)^p v$. With the choice \eqref{eq:R}, we set
\[
 a_s=K\big((\log R_s)_+\big)^p,\qquad
 F_{R_s}(v)=a_sv-f(v).
\]
Since $y=\bar y+w$, subtracting the equation for $\bar y$ from
\eqref{eq:main} gives
\begin{equation}\label{eq:w}
 \Ls w=\one_\omega h-g+F_{R_s}(\bar y+w)-F_{R_s}(\bar y).
\end{equation}
Thus the only change due to the initial datum, apart from $g$, is
that the remainder is now evaluated through its increment at $\bar y$.
When $\bar y=0$, we recover exactly the source $F_{R_s}(w)$.

As in Section~\ref{sec:linear}, we divide the source by $R_s$.
Writing $w=R_sz$, we are led to the following estimate.
\begin{lemma}\label{lem:remainder}
For $s$ sufficiently large, let $\|z\|_2\le1$ and $|z|\le\Lambda_s^m$
almost everywhere in $Q$. Set
\begin{equation}\label{eq:G}
 G_s(z)=\frac{F_{R_s}(\bar y+R_sz)-F_{R_s}(\bar y)-g}{R_s}.
\end{equation}
Then
\[
 \|G_s(z)\|_2+\|\Lambda_s^{-m}G_s(z)\|_\infty
 \le Cs^{p-1}\log(2+s).
\]
\end{lemma}
\begin{proof}
Set $w=R_sz$. Since $F_{R_s}(v)=a_sv-f(v)$, the linear terms
cancel in $F_{R_s}(\bar y+w)-F_{R_s}(\bar y)-F_{R_s}(w)$.
Thus \eqref{eq:G} reads
\[
 G_s(z)=\frac{F_{R_s}(w)}{R_s}
 -\frac{f(\bar y+w)-f(\bar y)-f(w)}{R_s}-\frac{g}{R_s}.
\]
Let us first estimate the interaction between $\bar y$ and $w$.
Since $f'$ is continuous and
$|f''(r)|\le C\log^{p-1}(2+|r|)/(2+|r|)$ for $r\ne0$, $f'$ is
globally Lipschitz. Hence
\[
 |f(\bar y+w)-f(\bar y)-f(w)|
 =\left|\int_0^w\big(f'(\bar y+r)-f'(r)\big)\,dr\right|
 \le C|\bar y||w|.
\]
Dividing by $R_s$ and using $w=R_sz$, we obtain
\[
 \frac{|f(\bar y+w)-f(\bar y)-f(w)|}{R_s}
 \le C\|\bar y\|_\infty |z|.
\]
This bound is uniform in $s$, even near the time endpoints where
$R_s$ tends to zero. Moreover, $\|g/R_s\|_\infty\le Ce^{-s}$ by
\eqref{eq:gsmall}. It therefore remains to estimate $F_{R_s}(R_sz)/R_s$.

When $R_s\ge2$ and $|z|\le1$, we can apply \eqref{simple} directly
with $R=R_s$ and $r=R_sz$. Dividing by $R_s$ gives
\[
 \frac{|F_{R_s}(R_sz)|}{R_s}
 \le C(\log R_s)^{p-1}\le Cs^{p-1}.
\]
Here we must also allow $R_s<2$ and $|z|$ as large as $\Lambda_s^m$.
The quantity to estimate is
\[
 |z|\left|\log(2+R_s|z|)-(\log R_s)_+\right|.
\]
We distinguish two cases according to whether the potential $a_s$
contains the full logarithm or vanishes.

If $R_s\ge1$, then $\beta\le B$, so $\Lambda_s\le Cs\beta\le C_Bs$
and $|z|\le C_Bs^m$. As in \eqref{simple}, we factor out $R_s$. This gives
\[
 \log(2+R_s|z|)-\log R_s=\log\left(\frac{2}{R_s}+|z|\right).
\]
The right-hand side is at most $\log(2+C_Bs^m)\le C\log(2+s)$.
If it is negative and $z\ne0$, then $0<|z|<1$ and its absolute value
is at most $\log(1/|z|)$. Multiplication by $|z|$ removes this
singularity since $r|\log r|\le 1/e$ for $0<r\le1$.

If $R_s<1$, then $(\log R_s)_+=0$. Now $\Lambda_s$ may be large,
but the exponential decay of $R_s$ compensates for it. Indeed,
$\beta>B$ and $s\ge1$ give
\[
 R_s|z|\le e^{-s(\beta-B)}\Lambda_s^m
 \le Cs^m\beta^m e^{-(\beta-B)}\le C_Bs^m .
\]
Thus $0\le\log(2+R_s|z|)\le C\log(2+s)$.

In both cases we obtain
\[
 |z|\left|\log(2+R_s|z|)-(\log R_s)_+\right|
 \le C\big(1+|z|\log(2+s)\big).
\]
Both logarithms are bounded by $Cs$. The mean value theorem applied
to $r\mapsto r^p$ therefore gives
\begin{equation}\label{eq:gain}
 \frac{|F_{R_s}(R_sz)|}{R_s}
 \le Cs^{p-1}\big(1+|z|\log(2+s)\big).
\end{equation}

Combining \eqref{eq:gain} with the bounds on the interaction term and $g/R_s$ gives
\[
 |G_s(z)|\le Ce^{-s}+C\|\bar y\|_\infty |z|
          +Cs^{p-1}\big(1+|z|\log(2+s)\big).
\]
The result follows from $\|z\|_2\le1$ and $|z|\le\Lambda_s^m$.
\end{proof}
\begin{remark}
The gain of one logarithm in \eqref{eq:gain} concerns the size of
the source. Its derivative with respect to $z$ at zero can still be
of order $s^p$. This is why we use Schauder's fixed point theorem.
\end{remark}

\section{The fixed point argument}\label{sec:fixedpoint}
We shall apply Schauder's fixed point theorem in $L^2(Q)$ to the
trajectory $w$. The normalized variable $z=w/R_s$ will only be used
to estimate the nonlinear source and to define the invariant set
\[
 \BB=\left\{v\in L^2(Q)\,:\,
 \left\|\frac{v}{R_s}\right\|_2\le1,\quad
 |v|\le R_s\Lambda_s^m\ \text{a.e. in }Q\right\}.
\]
Denote by $\mathcal W_s$ the linear map $G\mapsto w$ of
Proposition~\ref{prop:linear}. For $v\in\BB$, set
\[
 \mathcal T_s(v)=\mathcal W_s\big(G_s(v/R_s)\big),
\]
where $G_s$ is defined by \eqref{eq:G}.

\begin{proposition}\label{fixed}
For $s$ sufficiently large, $\mathcal T_s$ admits a fixed point in $\BB$.
\end{proposition}
\begin{proof}
\step{Step 1. Invariance}
The set $\BB$ is nonempty and convex. It is closed in $L^2(Q)$
by almost everywhere convergence along a subsequence and Fatou's lemma.
For $v\in\BB$, we can apply Lemma~\ref{lem:remainder} to $z=v/R_s$.
Together with Propositions~\ref{prop:linear} and~\ref{prop:pointwise},
this gives
\[
 \left\|\frac{\mathcal T_s(v)}{R_s}\right\|_2+
 \left\|\frac{\mathcal T_s(v)}{R_s\Lambda_s^m}\right\|_\infty
 \le Cs^{p-5/2}\log(2+s).
\]
Since the right-hand side tends to zero, we fix $s$ large enough
so that $\mathcal T_s(\BB)\subset\BB$.

\step{Step 2. Compactness}
Let $w=\mathcal W_s(G)$ and let $h$ be the associated control.
Since $R_s$ and $R_s\Lambda_s^{3/2}$ are bounded for fixed $s$,
\eqref{eq:energy} yields
\[
 \|R_sG+\one_\omega h-a_sw\|_2\le C_s\|G\|_2 .
\]
By the standard energy estimate for \eqref{eq:lin},
\[
 \|w\|_{L^2(0,T;H^1_0(\Om))}
 +\|\partial_t w\|_{L^2(0,T;H^{-1}(\Om))}\le C_s\|G\|_2 .
\]
Hence $\mathcal W_s$ is compact on $L^2(Q)$ by the Aubin--Lions
lemma \cite{S87}. Since $G_s(v/R_s)$ is bounded in $L^2(Q)$ uniformly
for $v\in\BB$ by Lemma~\ref{lem:remainder}, $\mathcal T_s(\BB)$
is relatively compact in $L^2(Q)$.

\step{Step 3. Continuity}
Let $v_k,v\in\BB$ with $v_k\to v$ in $L^2(Q)$. By \eqref{eq:G},
\[
 R_s\big(G_s(v_k/R_s)-G_s(v/R_s)\big)
 =a_s(v_k-v)-f(\bar y+v_k)+f(\bar y+v).
\]
The right-hand side tends to zero in $L^2(Q)$ since $f$ is Lipschitz
on the common bounded range of $\bar y+v_k$ and $\bar y+v$.
Thus we have convergence of the normalized sources against every
test function of the form $R_s\varphi$, $\varphi\in L^2(Q)$.
These functions are dense in $L^2(Q)$ since $R_s>0$ almost everywhere.
By the uniform bound of Step 2, we obtain
\[
 G_s(v_k/R_s)\rightharpoonup G_s(v/R_s)\quad\text{in }L^2(Q).
\]
The compactness and linearity of $\mathcal W_s$ then yield
$\mathcal T_s(v_k)\to\mathcal T_s(v)$ in $L^2(Q)$.
Schauder's fixed point theorem concludes the proof.
\end{proof}

We now give the proof of our main result.

\begin{proof}[Proof of Theorem~\ref{thm:main}]
Let $w\in\BB$ be a fixed point given by Proposition~\ref{fixed}
and set $z_s=w/R_s$. By definition of $\mathcal T_s$, the trajectory
$w$ solves \eqref{eq:lin} with $G=G_s(z_s)$ for some control $h$.
By \eqref{eq:G}, this is precisely \eqref{eq:w}. Adding the equation
of Proposition~\ref{lift} shows that $y=\bar y+w$ solves \eqref{eq:main}
with $y(0)=y_0$ and $y(T)=0$. Finally, $w$ is bounded by
$R_s\Lambda_s^m$ and $h$ belongs to $L^\infty(Q_\omega)$ by
Proposition~\ref{prop:pointwise}. This concludes the proof.
\end{proof}

\section{Extensions and open questions}\label{extensions}
We discuss possible extensions of Theorem~\ref{thm:main}.

\subsection{An elliptic problem}
In \cite{EL}, S.~Ervedoza and I introduced an elliptic toy model to
study the cost of control without the difficulties of parabolic
observability. Here the elliptic setting also avoids the singularities
of the Carleman weight at the time endpoints.

The argument of this paper adapts to this model in any dimension.
For $f$ given by \eqref{model}, $1<p<2$, any $F\in L^\infty(\Om)$
can be modified inside $\omega$ so that the resulting Dirichlet
problem admits a bounded solution. More precisely, there exist
$h\in L^\infty(\omega)$ and $u\in H^2(\Om)\cap H^1_0(\Om)\cap L^\infty(\Om)$
such that
\[
 -\Delta u+f(u)=F+\one_\omega h\quad\text{in }\Om,\qquad
 u=0\quad\text{on }\partial\Om.
\]

\subsection{Other nonlinearities}\label{sec:other}
The proof applies directly to nonlinearities of the form
\[
 f(r)=r\Phi(\log(2+|r|))+g_0(r),
 \qquad |\Phi'(\ell)|\le C(1+\ell)^{p-1},\quad 1<p<2,
\]
where $\Phi\in C^1([0,\infty))$ and $g_0$ is locally Lipschitz with
$|g_0(r)|\le C|r|\log^\gamma(2+|r|)$ for some $0\le\gamma<3/2$.
The corresponding potential is $\Phi((\log R_s)_+)$, and $g_0$ can
be included in the source term.

\subsection{Lower order terms and parabolic systems}
A first extension is to allow a real coefficient $K\in W^{1,\infty}(Q)$
in \eqref{model}. The same argument applies with
$a_s(t,x)=K(t,x)((\log R_s(t,x))_+)^p$.
It would also be natural to consider systems of the form
\[
 \partial_t y-\Delta y+\sum_{i=1}^n B_i(t,x)\partial_i y+C(t,x)y
 +\mathcal F(t,x,y)=\one_\omega Dh ,
\]
where $y$ takes values in $\R^N$, $D$ is a constant $N\times m$ matrix
and $\mathcal F_j(t,x,y)=K_j(t,x)y_j\log^{p_j}(2+|y_j|)$ with
$1<p_j<2$. When $D$ is the identity, the natural starting point is
to sum the scalar Carleman estimates and absorb the lower order terms.
One would then have to track the first order couplings in the bootstrap. See  \cite{FCG06}, \cite{ABGT11} for related control problems.

\appendix
\section{Proof of Proposition~\ref{prop:pointwise}}\label{app:bootstrap}
We first recall the parabolic regularity estimate used in the proof.
We refer to \cite[Theorems 2.9 and 5.2]{KRW22} for the Dirichlet
estimate in divergence form and the parabolic Sobolev embedding,
respectively, with equal space and time exponents.
Alternatively, the estimate follows from the classical bounds on the
Dirichlet heat kernel and its spatial gradient in
\cite[Chapter~IV, Theorem~16.3]{LSU68} by Young's convolution inequality.
\begin{lemma}\label{heat}
Let $2\le q<r\le\infty$ with $1/q-1/r<1/(n+2)$.
For $E\in L^q(Q;\R^n)$ and $F\in L^q(Q)$, let $Z$ solve
\[
 \left\{\begin{aligned}
 \partial_t Z-\Delta Z&=\operatorname{div} E+F &&\text{in }Q,\\
 Z&=0 &&\text{on }\Sigma,\\
 Z(0,\cdot)&=0 &&\text{in }\Om .
 \end{aligned}\right.
\]
Then $\|Z\|_r\le C(\|E\|_q+\|F\|_q)$. By time reversal the same
estimate holds for $-\partial_t Z-\Delta Z=\operatorname{div}E+F$
with $Z(T,\cdot)=0$.
\end{lemma}

\begin{proof}[Proof of Proposition~\ref{prop:pointwise}]
Set $A=\|G\|_2+\|\Lambda_s^{-m}G\|_\infty$, which we may assume finite.
Recall that $m=3J$ with $J>(n+2)/2$.

\step{Step 1. The bootstrap argument}
By \eqref{eq:lin} and \eqref{eq:wh}, the equations for $w$ and $P$ are
\begin{equation}\label{app:system}
 \left\{\begin{aligned}
 \partial_t w-\Delta w+a_sw
 &=R_sG-\one_\omega R_s^2\Lambda_s^3P &&\text{in }Q,\\
 -\partial_t P-\Delta P+a_sP&=w/R_s^2 &&\text{in }Q .
 \end{aligned}\right.
\end{equation}
We see that any improvement in the integrability of $w$ can be used
in the second equation, and conversely for $P$ in the first one.
We shall apply Lemma~\ref{heat} successively with the exponents
\[
 \frac1{q_j}=\frac12-\frac{j}{2J},\qquad 0\le j\le J.
\]
Indeed, $q_0=2$, $q_J=\infty$ and
$1/q_j-1/q_{j+1}=1/(2J)<1/(n+2)$.

We prove by induction that, for $0\le j\le J$,
\begin{equation}\label{induction}
 \left\|\Lambda_s^{-3j}\frac{w}{R_s}\right\|_{q_j}
 +\left\|\Lambda_s^{3/2-3j}R_sP\right\|_{q_j}
 \le C_j s^{-3/2}A .
\end{equation}
For $j=0$ this follows from \eqref{eq:energy}, \eqref{dualbound}
and the estimate of $\|P\|_{\HH}$ in Proposition~\ref{prop:linear}.
The case $j=J$ is the desired estimate \eqref{supest}.
For the source term we have, by H\"older's inequality,
\begin{equation}\label{interp}
 \|\Lambda_s^{-3j}G\|_{q_j}
 \le\|G\|_2^{1-j/J}\|\Lambda_s^{-m}G\|_\infty^{j/J}\le A
 \qquad(0<j<J),
\end{equation}
and the bound by $A$ is immediate for $j=0,J$.

\step{Step 2. Equations for the next two weighted functions}
Assume \eqref{induction} holds for some $j<J$. For this step write
$k=3(j+1)$ and set
\[
 \widetilde w=\Lambda_s^{-k}\frac{w}{R_s},\qquad
 \widetilde P=\Lambda_s^{3/2-k}R_sP .
\]
Our aim is to estimate $\widetilde w$ and $\widetilde P$ in
$L^{q_{j+1}}(Q)$. We give the computations for both equations.
Since $\Lambda_s$ depends only on time and $R_s=e^{s(B-\beta)}$,
\begin{align*}
 \partial_t\widetilde w
 &=\frac{\Lambda_s^{-k}}{R_s}\partial_t w+
 \left(s\partial_t\beta-k\frac{\Lambda_s'}{\Lambda_s}\right)\widetilde w,\\
 \nabla\widetilde w
 &=\frac{\Lambda_s^{-k}}{R_s}\nabla w+s\widetilde w\nabla\beta .
\end{align*}
Taking the divergence in the last identity and substituting for
$\nabla w$ gives
\[
 \Delta\widetilde w=\frac{\Lambda_s^{-k}}{R_s}\Delta w+
 2s\operatorname{div}(\widetilde w\nabla\beta)
 -(s\Delta\beta+s^2|\nabla\beta|^2)\widetilde w .
\]
Thus the first equation of \eqref{app:system} yields
\begin{equation}\label{app:forward}
 \begin{aligned}
 \partial_t\widetilde w-\Delta\widetilde w
 &=-2s\operatorname{div}(\widetilde w\nabla\beta)
   +\Lambda_s^{-k}G-\one_\omega\Lambda_s^{3/2}\widetilde P\\
 &\quad+\left(s\partial_t\beta-k\frac{\Lambda_s'}{\Lambda_s}
 +s\Delta\beta+s^2|\nabla\beta|^2-a_s\right)\widetilde w .
 \end{aligned}
\end{equation}
For the second equation, the exponential weight now appears in the
numerator. Hence
\begin{align*}
 -\partial_t\widetilde P
 &=-\Lambda_s^{3/2-k}R_s\partial_t P+
 \left(s\partial_t\beta+(k-3/2)\frac{\Lambda_s'}{\Lambda_s}\right)\widetilde P,\\
 \nabla\widetilde P
 &=\Lambda_s^{3/2-k}R_s\nabla P-s\widetilde P\nabla\beta,\\
 \Delta\widetilde P
 &=\Lambda_s^{3/2-k}R_s\Delta P-2s\operatorname{div}(\widetilde P\nabla\beta)
 +(s\Delta\beta-s^2|\nabla\beta|^2)\widetilde P .
\end{align*}
It follows that
\begin{equation}\label{app:backward}
 \begin{aligned}
 -\partial_t\widetilde P-\Delta\widetilde P
 &=2s\operatorname{div}(\widetilde P\nabla\beta)
 +\Lambda_s^{3/2}\widetilde w\\
 &\quad+\left(s\partial_t\beta+(k-3/2)\frac{\Lambda_s'}{\Lambda_s}
 -s\Delta\beta+s^2|\nabla\beta|^2-a_s\right)\widetilde P .
 \end{aligned}
\end{equation}

\step{Step 3. Application of Lemma~\ref{heat}}
The reason for writing the first order terms in divergence form is
that \eqref{induction} gives no estimate on the gradients.
By \eqref{beta}, \eqref{eq:R} and \eqref{eq:potential},
\[
 s|\nabla\beta|+s|\Delta\beta|\le C\Lambda_s,\qquad
 s|\partial_t\beta|+|\Lambda_s'|/\Lambda_s+|a_s|\le C\Lambda_s^2 .
\]
Thus all the coefficients on the right-hand sides of
\eqref{app:forward} and \eqref{app:backward}, including the coupling
coefficients, are bounded by $C\Lambda_s^2$ for $\Lambda_s\ge1$.
This explains the choice of three additional inverse powers of
$\Lambda_s$ at each step. Indeed, by \eqref{induction},
\begin{align*}
 \|\Lambda_s^2\widetilde w\|_{q_j}+\|\Lambda_s^2\widetilde P\|_{q_j}
 &\le \frac{C}{s}\left(
 \left\|\Lambda_s^{-3j}\frac{w}{R_s}\right\|_{q_j}
 +\left\|\Lambda_s^{3/2-3j}R_sP\right\|_{q_j}\right)\\
 &\le C_j s^{-5/2}A .
\end{align*}
Similarly, \eqref{interp} gives
$\|\Lambda_s^{-k}G\|_{q_j}\le Cs^{-3}A$.

On interior time strips, $P$ has zero lateral trace by
\eqref{eq:carleman} and density. To apply Lemma~\ref{heat} without assuming
any time trace for the weighted functions, fix $s$ and choose, for
$0<\varepsilon<T/4$, a smooth time cutoff $0\le\chi_\varepsilon\le1$
vanishing within $\varepsilon$ of either endpoint, equal to one on
$[2\varepsilon,T-2\varepsilon]$ and satisfying
$|\chi_\varepsilon'|\le C/\varepsilon$.

Since the equations are first order in time, the only additional
source terms are $\chi_\varepsilon'\widetilde w$ and
$-\chi_\varepsilon'\widetilde P$. The key point is that each new
weighted function contains an extra factor $\Lambda_s^{-3}$ compared
with the preceding step. On the support of $\chi_\varepsilon'$,
either $t\le2\varepsilon$ or $T-t\le2\varepsilon$, so
\[
 |\chi_\varepsilon'|\Lambda_s^{-3}
 \le \frac{C}{\varepsilon}\left(\frac{t(T-t)}{s}\right)^3
 \le \frac{C}{\varepsilon}\left(\frac{2T\varepsilon}{s}\right)^3
 \le C_T\frac{\varepsilon^2}{s^3}.
\]
Thus the three powers of $\varepsilon$ supplied by the weight
more than compensate for the one lost by differentiating the cutoff.
By \eqref{induction},
\begin{align*}
 \|\chi_\varepsilon'\widetilde w\|_{q_j}
 +\|\chi_\varepsilon'\widetilde P\|_{q_j}
 &\le C_T\frac{\varepsilon^2}{s^3}
 \left(\|\Lambda_s^3\widetilde w\|_{q_j}
 +\|\Lambda_s^3\widetilde P\|_{q_j}\right)\\
 &\le C_j\varepsilon^2 s^{-9/2}A .
\end{align*}
Both terms therefore tend to zero uniformly for $s\ge s_0\ge1$.
Applying Lemma~\ref{heat} to $\chi_\varepsilon\widetilde w$ and
$\chi_\varepsilon\widetilde P$ and letting $\varepsilon\to0$ at fixed
$s$ gives
\[
 \|\widetilde w\|_{q_{j+1}}+\|\widetilde P\|_{q_{j+1}}
 \le C_j(s^{-5/2}+s^{-3})A\le C_{j+1}s^{-3/2}A .
\]
Indeed, the estimate holds on every interior time strip with the
same constant, including when $q_{j+1}=\infty$.
This proves \eqref{induction} at rank $j+1$ and concludes the induction.
Finally, by \eqref{eq:wh},
\[
 |h|=R_s\Lambda_s^{m+3/2}
 \left|\Lambda_s^{3/2-m}R_sP\right|\quad\text{in }Q_\omega .
\]
Since $R_s\Lambda_s^{m+3/2}$ is bounded for fixed $s$,
\eqref{supest} gives $h\in L^\infty(Q_\omega)$.
\end{proof}

\clearpage\phantomsection\addcontentsline{toc}{section}{References}
\small
\bibliographystyle{alpha}
\bibliography{FCZ_article_v26}
\end{document}